\documentclass[11pt,reqno,oneside]{amsart}
\usepackage[letterpaper,textwidth=6.22in,textheight=8.88in,centering,headheight=14pt]{geometry}
\usepackage{amssymb,mathtools,microtype}
\usepackage[hidelinks,bookmarksnumbered]{hyperref}
\hypersetup{pdftitle={Stability and instability of the two-dimensional Couette flow at low Sobolev regularity},
  pdfsubject={Sobolev stability thresholds, nonlinear transport and enhanced dissipation}}
\numberwithin{equation}{section}
\newtheorem{theorem}{Theorem}[section]
\newtheorem{proposition}[theorem]{Proposition}
\newtheorem{lemma}[theorem]{Lemma}

\theoremstyle{remark}
\newtheorem{remark}[theorem]{Remark}
\newcommand{\R}{\mathbb R}
\newcommand{\Z}{\mathbb Z}
\newcommand{\T}{\mathbb T}
\newcommand{\eps}{\varepsilon}
\newcommand{\la}{\langle}
\newcommand{\ra}{\rangle}
\newcommand{\nq}{\neq}
\newcommand{\dd}{\,d}
\newcommand{\wh}{\widehat}
\newcommand{\ind}{\mathbf 1}
\newcommand{\D}{\mathcal D}
\newcommand{\I}{\mathcal I}
\newcommand{\M}{\mathcal M}
\newcommand{\Lt}{\Lambda_t}
\DeclareMathOperator{\sgn}{sgn}
\allowdisplaybreaks[2]
\title[Couette flow at low Sobolev regularity]
{Stability and instability of the two-dimensional Couette flow at low Sobolev regularity}

\author{ Weiren Zhao}
\address[W. Zhao]{Department of Mathematics, New York University Abu Dhabi, Saadiyat Island, P.O. Box 129188, Abu Dhabi, United Arab Emirates.}
\email{zjzjzwr@126.com, wz19@nyu.edu}

\begin{document}
\begin{abstract}
We prove nonlinear stability of the two-dimensional Couette flow on
$\T\times\R$ for initial vorticity perturbations satisfying
$\|\omega_{\rm in}\|_{H^s}\le c_s\nu^{\max\{1/3,\,1/2-s/5\}}$, $s>0$.
We obtain enhanced dissipation and weak inviscid damping. We prove the sharpness of the Sobolev regularity $5/6$ for perturbations within the size $\nu^{1/3}$. For $0<s\le5/6$ we also prove sharpness of this size for the uniform-in-time $H^s$ bound in the moving frame
\end{abstract}
\maketitle

\section{Introduction}\label{sec:intro}

In this paper we study the stability of the Couette flow $(y,0)$ for
the two-dimensional incompressible Navier--Stokes equations on
$\T\times\R$, where $\T=\R/(2\pi\Z)$.
\begin{equation}\label{NS}
 \begin{cases}
 \partial_t\omega+y\partial_x\omega+u\cdot\nabla\omega-\nu\Delta\omega=0,\\
 u=(-\partial_y,\partial_x)(-\Delta)^{-1}\omega,\\
 \omega|_{t=0}=\omega_{\rm in}.
 \end{cases}
\end{equation}
Here $u=(u^1,u^2)$ is the perturbation of the velocity and $\omega=\partial_y u^1-\partial_x u^2$ is the perturbation vorticity.

Let us consider first the linearized
equation. By the Fourier transform, it is easy to write the solution to the linearized Navier--Stokes equation
\[
 \wh\omega(t,k,\xi-kt)=\wh\omega_{\rm in}(k,\xi)
 \exp\left\{-\nu\int_0^t\big(k^2+(\xi-k\tau)^2\big)\dd\tau\right\}.
\]
The estimate $\int_0^t\big(k^2+(\xi-k\tau)^2\big)\dd\tau\geq k^2t^3/12$ gives the linear enhanced dissipation. We also have that the associated stream function $\psi=\Delta^{-1}\omega$ satisfies
\begin{align*}
\wh\psi(t,k,\xi-kt)=-\frac{\wh\omega_{\rm in}(k,\xi)}{k^2+(\xi-kt)^2}
 \exp\left\{-\nu\int_0^t\big(k^2+(\xi-k\tau)^2\big)\dd\tau\right\}.
\end{align*}
It, together with the fact that
\[
 \int_\R\frac{k^2}{k^2+(\xi-kt)^2}\dd t=\pi,
\]
gives the inviscid damping estimate
$\|\partial_x u\|_{L^2(0,\infty;L^2)}\le\sqrt{\pi}\|\omega_{\rm in}\|_2$.
We refer to \cite{BM, IJ, IJmon, MZmon, WZZ} for the recent inviscid damping results for the two-dimensional Euler equations.

In the nonlinear problem, a mode near its critical time can excite
another mode whose critical time is later. This phenomenon is called the Orr mechanism. To control the growth caused by the Orr mechanism. There are two ways. One is to pay the regularity. 
Bedrossian, Masmoudi and Vicol
\cite{BMV} established nonlinear enhanced dissipation and inviscid
damping with a smallness condition independent of the viscosity on the
Gevrey part of the data. The other one is to pay smallness. With Masmoudi, the author \cite{MZ} obtained the asymptotic stability with $\nu^{1/3}$ perturbations at high Sobolev regularity. For much lower regularity, one may expect to pay more smallness. With Masmoudi, the author  \cite{MZcrit} proved enhanced dissipation at size $\nu^{1/2}$, assuming smallness of the vorticity in $H_x^{\log}L_y^2$, which requires only a logarithmic weight in the horizontal frequency; see also \cite{BVW}. This size $\nu^{1/2}$ was proved to be sharp for critical regularity \cite{LMZCPAM}. Li, Masmoudi and the author \cite{LMZ} studied the dependence of the size $\nu^\beta$, $0\le\beta\le1/3$, on the Gevrey regularity. Wei and Zhang \cite{WZ} proved stability at size $\nu^{1/3}$ for
initial vorticity in $H^2$, even with only vertical dissipation.
In addition to enhanced dissipation, they obtained the decay rates
$(1+t)^{-1}$ and $(1+t)^{-2}$ for the nonzero modes of the horizontal and vertical velocities, respectively. As observed in \cite[Remark~1.2]{WZ}, two derivatives are needed for the second rate even in the linear inviscid problem. We also refer to \cite{CLWZ,CLM,WZchannel} and \cite{BGM,CWZ,WZ3D} for other stability threshold results of Couette flow in
two-dimensional channels in three dimensions.

In this paper, we want to study how the size depends on the regularity for lower Sobolev regularities. At low regularity there is a second difficulty: the vertical velocity of a low horizontal mode can transport a rapidly oscillating vorticity and create large vertical frequencies in the moving frame.

\subsection{Main results}
Following \cite{WZ}, we first introduce the vector field
\[
 \qquad \Lt^2=1-\partial_x^2-(\partial_y+t\partial_x)^2.
\]
The symbol of $\Lt$ is $\Lt(k,\xi)=\la k,\xi+tk\ra$, where
$\la a,b\ra=(1+a^2+b^2)^{1/2}$ and $\la a\ra=(1+a^2)^{1/2}$. In particular,
$\|\Lt^s f\|_2=\|f(x+ty,y)\|_{H^s}$ and $\Lt^s$ commutes with
$\partial_t+y\partial_x$. 

\begin{theorem}\label{thm:main}
Let $s>0$ and set
\begin{equation}\label{beta}
 \beta(s)=
 \begin{cases}
 \frac12-\frac{s}{5}, & 0<s<\frac56,\\[2pt]
 \frac13, & s\ge\frac56 .
 \end{cases}
\end{equation}
There exist $\eps_0,c,C>0$, depending only on $s$, such that the
following holds for $0<\nu\le1$. Assume that $u_{\rm in}\in L^2$ is
divergence free and that its vorticity satisfies
\[
 \eps:=\|\omega_{\rm in}\|_{H^s}\le\eps_0\nu^{\beta(s)}.
\]
Then the global solution of \eqref{NS} satisfies, for every $t\ge0$,
\begin{align}
 \|\omega_0(t)\|_{H^s}
       +e^{c\nu^{1/3}t}\|\Lt^s\omega_{\nq}(t)\|_2
       &\le C\eps , \label{stability}\\
 \int_0^\infty e^{2c\nu^{1/3}\tau}
       \|\Lambda_\tau^s\partial_x u(\tau)\|_2^2\dd\tau
       &\le C\eps^2 . \label{damping}
\end{align}
Here 
 $f_0(y)=P_0f(y)=\frac1{2\pi}\int_\T f(x,y)\dd x$ is the zero mode and 
$ f_{\nq}=P_{\nq}f=f-f_0$ are the non-zero modes. 
\end{theorem}

\begin{remark}
This result together with \cite{MZcrit, LMZ} completes the dependence between the stability threshold and the regularities, from $(H^{\rm log}_xL_y^2, \nu^{1/2})$, to Sobolev $(H^s, \nu^{\min\{1/3,1/2-s/5\}})$ with $s>0$, to Gevrey class $(\mathcal{G}_{\sigma},\nu^{\max\{0,\frac{1-2\sigma}{3-3\sigma}\}})$ with $\sigma\in[0,1]$. 
\end{remark}
Our second result shows that $5/6$ is the smallest Sobolev
exponent for which \eqref{stability} holds at size $c\nu^{1/3}$.

\begin{theorem}\label{thm:instability}
Let $0<s<5/6$. There exists $\delta=\delta(s)>0$ such that for all
sufficiently small $\nu>0$ there exist real initial data
$\omega_{\rm in}\in C_c^\infty(\T\times\R)$ with $P_0\omega_{\rm in}=0$,
$u_{\rm in}\in L^2$, and a time $T=T(\nu)$ with $T\to\infty$ and $\nu T^5\to0$ as
$\nu\to0$, for which the solution of \eqref{NS} satisfies
\begin{equation}\label{instability}
 \|\omega_{\rm in}\|_{H^s}\le \nu^{1/3+\delta},\qquad
 \inf_{\Phi}\|\omega_{\nq}(T,x+Ty+\Phi(y),y)\|_{H^s}
       \ge \nu^{1/3-\delta}.
\end{equation}
The infimum is taken over all measurable $\Phi:\R\to\R$.

Moreover, for $0<s\le5/6$ and any $\rho_\nu$ with
$\rho_\nu/\nu^{\beta(s)}\to\infty$, there are data of the same class
with $0<\|\omega_{\rm in}\|_{H^s}\le\rho_\nu$ such that at
$T=\lfloor\nu^{-1/5}\rfloor$,
\begin{equation}\label{sharp-radius}
 \inf_\Phi\frac{\|\omega_{\nq}(T,x+Ty+\Phi(y),y)\|_{H^s}}
                   {\|\omega_{\rm in}\|_{H^s}}\longrightarrow\infty
 \qquad\text{as }\nu\to0 .
\end{equation}
\end{theorem}

Taking $\Phi=0$ gives the norm $\|\Lambda_T^s\omega_{\nq}(T)\|_2$.
Thus \eqref{sharp-radius} proves sharpness of \eqref{stability} for
$0<s\le5/6$ already without the exponential weight. Allowing $\Phi$
shows that a change of coordinates following the zero mode $u_0^1$
cannot remove the growth. The conclusion concerns the $H^s$ bound, not the failure of
enhanced dissipation in $L^2$ or of \eqref{damping} alone.

\begin{remark}\label{rem:rates}
Theorem~\ref{thm:main} requires smallness only of the vorticity.
In particular, the constants do not depend on $\|u^1_{{\rm in},0}\|_2$.
The proof uses the horizontal dissipation. The constants need not be
uniform as $s\downarrow0$.
\end{remark}

The pointwise damping rates also follow from \eqref{stability}.
For $j=1,2$ and $0\le a\le\min\{s,j\}$, we have
\begin{equation}\label{point}
 \|\Lt^{s-a}\partial_x u^j_{\nq}(t)\|_2
 \le C\eps\la t\ra^{-a}e^{-c\nu^{1/3}t}.
\end{equation}
Indeed, for $k\ne0$ let $v(k,\xi)=|k|/(k^2+\xi^2)^{1/2}$.
The Biot--Savart law gives $|k\wh u^j|\le v^j|\wh\omega|$ and
$\la t\ra v\lesssim\Lt(k,\xi)$ since
$|kt|\le|\xi+kt|+|\xi|$. This proves \eqref{point}. In particular,
for $s=1$ we obtain decay at rate $\la t\ra^{-1}$ for both components
of $u_{\nq}$ at size $\nu^{1/3}$. Notice that \eqref{point} trades
regularity for time decay, whereas \eqref{damping} retains all $s$
derivatives. For $s\le1/2$ even the unweighted $L^2_tL^2$ bound for
$\partial_x u$ does not follow uniformly in $\nu$ from \eqref{point}.

\subsection{Main ideas of the stability proof}\label{sec:ideas}
We follow the approach of Wei and Zhang \cite{WZ}, who divided the
time interval at $\nu^{-1/6}$ and introduced a bounded multiplier to
control the reaction term. For a related treatment of fluid echoes in
several dissipative systems we refer to Knobel \cite{Knobel}.
We explain how to choose the time interval and the frequency weights
when the vorticity has less than one derivative. For simplicity take
$0<s\le5/6$ in this discussion.

\smallskip
\noindent\emph{The time scale $\nu^{-1/5}$.}
The term which determines the short time estimate is
$u^2\partial_y\omega$. In a frequency region where
$\Lt(k,\xi)\le T$, the vertical derivative can be as large as
$(1+t)T$. On the other hand, on each dyadic annulus
$\Lt(k,\xi)\approx N$ the $L^2_{k,\xi}$ norm of
$\ind_{k\ne0}(k^2+\xi^2)^{-1/2}$ is uniformly bounded.
Summing the commutator bound up to frequency $T$ and using
$1+t\le2T$ for $0\le t\le T$, we are led to estimate
\[
 T^{2-s}\int_0^T\|\Lt^s\partial_x u\|_2\dd t
 \lesssim T^{5/2-s}\|\Lt^s\partial_x u\|_{L^2(0,T;L^2)},\qquad T\ge1 .
\]
Above frequency $T$ we keep the derivative on the vorticity and use viscous dissipation
together with the same velocity estimate. This gives
$\nu^{-1/2}T^{-s}$. Equating the two bounds yields
\[
 T_0=\nu^{-1/5},\qquad
 T_0^{5/2-s}=\nu^{-1/2}T_0^{-s}=\nu^{-(1/2-s/5)}.
\]
To retain the commutator gain at short times we cut off the angular
multipliers for $|\xi|\gtrsim T_0|k|$. The error in the energy
inequality is of order $T_0^{-1}$ and is integrated only up to $T_0$.

\smallskip
\noindent\emph{The reaction term and the exponent $5/6$.}
For $t\ge T_0$, the preceding estimate of the low frequencies is no
longer available. Consider a velocity mode $(\ell,\eta)$ acting on a
vorticity mode $(k',\zeta)$, where $\ell\ne0$. Put
$w=\zeta+tk'$ and $B=\la k',w\ra$. When $B\le T_0$ the difficulty is
the factor $(t-T_0)|k'|$ in the estimate of $|\zeta|$. We observe that the
enhanced dissipation at horizontal frequency $k'$ allows us to replace
the Sobolev weight $B^s$ by
\begin{equation}\label{intro-weight}
 B^s+|k'|^s\big(\delta\nu^{1/3}(t-T_0)|k'|^{2/3}\big)^5,
\end{equation}
where $\delta$ is small. The second term vanishes at $T_0$, and its
time derivative is absorbed by the enhanced dissipation. Dividing
$(t-T_0)|k'|$ by \eqref{intro-weight} and taking the supremum in $t$
at fixed $(k',w)$ gives, up to a constant, for $k'\ne0$,
\begin{equation}\label{intro-opt}
 \nu^{-1/3}|k'|^{1/3-s/5}\la k',w\ra^{-4s/5}.
\end{equation}
The point is to integrate the \emph{square} of this expression in $w$
at fixed $k'$, rather than to sum in both variables. After removing
$\nu^{-1/3}$, the square integral over $|w|\le|k'|$ is comparable to
$|k'|^{5/3-2s}$. At $s=5/6$ the square is
\[
 |k'|^{1/3}\la k',w\ra^{-4/3},
\]
which has a bounded integral on the whole line, uniformly in $k'$.
For $s<5/6$ the extra factor in \eqref{intro-opt} relative to this
endpoint is at most $T_0^{5/6-s}$ on $B\le T_0$. This is precisely
the factor relating the short-time bound to $\nu^{-1/3}$.

\smallskip
\noindent\emph{The echo multiplier.}
The preceding computation suggests a modification of the multiplier $M_3$ in \cite{WZ}. We define
\begin{equation}\label{M3}
 \begin{split}
 \phi(r)&=\int_{-\infty}^{r}\frac{\dd z}{(1+z^2)^{2/3}},\\
 M_3(t,k,\xi)&=\sum_{\ell\ne0}\frac{1}{\ell^2}\,
 \phi\left(\frac{\sgn(\ell)(\xi+t(k-\ell))}
                  {|\ell|+\la k-\ell\ra}\right).
 \end{split}
\end{equation}
To see the reason for changing the profile, take $\ell=k'=1$ and
write $r=\xi+t$ at the output $k=2$. After extending the low-frequency
integral to the whole line, the Cauchy--Schwarz estimate gives
\[
 \int_\R\frac{\dd\eta}{(1+\eta^2)(2+(r-\eta)^2)^{2/3}}
 \approx\la r\ra^{-4/3}.
\]
The lower bound follows by restricting to $|\eta|\le1$; the upper
bound is a special case of \eqref{convolution} below. The derivative
of the arctangent in \cite{WZ} decays like $|r|^{-2}$, too fast to
dominate this convolution term by term. The derivative of $\phi$
has exactly the required decay and is still integrable. Thus $M_3$
is bounded and $\Upsilon=(-\partial_t+k\partial_\xi)M_3$ controls the
reaction term without a logarithmic loss at $s=5/6$.
The same $M_3$ works for all $\nu$ and $s$ and acts also on the zero
mode. The precise convolution estimate is given in Lemma~\ref{lem:reaction}.

\smallskip
\noindent\emph{The zero mode.}
The zero mode $u_0^1$ has no enhanced dissipation. Moreover, for
$s\le1/2$ we cannot bound $\|\partial_y u_0^1\|_\infty$ by the
vorticity energy. We use the commutator with $u_0^1\partial_x$ as in
\cite{WZ}, but keep the dependence on the vertical frequency $\eta$
of the zero mode. After division by the energy weights, the resulting
symbol is bounded by $C\min\{1,|k|/|\eta|\}$ at horizontal frequency
$k\ne0$. Its $L^2_\eta$ norm costs only $|k|^{1/2}$, which is
controlled by the factor $|k|^{2/3}$ in the enhanced dissipation.

\subsection{The instability mechanism and the critical regularity
\texorpdfstring{$s=5/6$}{s=5/6}}\label{sec:instability-ideas}
We return to the short time estimate. Its factor $T_0^{5/2-s}$ can
be seen directly in the transport of a single oscillation. Take
initial vorticity of the form
\[
 \omega_{\rm in}(x,y)=\frac{M}{N^2}G(Ny)(\cos x+\cos Nx),
 \qquad \eps\approx M N^{s-5/2},
\]
where $G$ is a fixed even, nonnegative smooth bump and $N$ is a large
integer. Both modes are localized on the same interval of length
of order $N^{-1}$. We first evolve the modes $k=\pm1$ by the linearized
Euler equation. Their vorticity is $M N^{-2}G(Ny)\cos(x-ty)$.
Up to time $N$ the factor $e^{-ity}$ varies by at most order one on
this interval. Since the Biot--Savart kernel at $k=1$ is bounded,
integration in $y$ gives a vertical velocity of order $M/N^3$.

The mode $N$, on the other hand, oscillates like $e^{iN(x-ty)}$.
The derivative $\partial_y$ contributes $-iNt$, so that the accumulated
phase and the viscous exponent up to time $N$ are of orders
\[
 \int_0^N Nt\,\frac{M}{N^3}\dd t\approx M,\qquad
 \nu\int_0^N N^2(1+t^2)\dd t\approx \nu N^5 .
\]
Thus we may take $N\approx\nu^{-1/5}$. At this scale,
\[
 M\approx\eps N^{5/2-s}
   \approx \frac{\eps}{\nu^{1/3}}\,N^{5/6-s}.
\]
At $\eps\approx\nu^{1/3}$ this formal calculation predicts a large phase precisely when
$s<5/6$. The same exponent appears in the reaction estimate: taking
the square root of the integral in $w$ gives $|k'|^{5/6-s}$.

A large phase alone need not increase a Sobolev norm. Here the first
mode produces a sinusoidal phase whose amplitude varies across the
interval of localization. In the moving frame two heights a distance
of order $(MN)^{-1}$ apart acquire an order one phase difference.
This yields a gain of $M^s$ in $H^s$. A horizontal translation can
change the argument of the sinusoid but not its amplitude.

We first estimate in $L^2_tL^2$ the difference between $u_{\nq}$ and
the velocity of the linearly transported first mode. For the vorticity,
linear evolution alone cannot produce growth in the moving frame.
We therefore retain the phase generated by the first mode in the
oscillations at $k=\pm N$. We estimate the error of this nonlinear
approximation in $L^\infty_tL^2$ and obtain
the $H^s$ lower bound by taking differences in $y$. For \eqref{instability}
we take $N$ below $\nu^{-1/5}$ so that $M\to\infty$ while
$M^2/\sqrt N\to0$.

\smallskip
\noindent
In Section~\ref{sec:energy} we introduce the multipliers and reduce
Theorem~\ref{thm:main} to two nonlinear estimates. We prove the
Fourier estimates in Section~\ref{sec:fourier} and the nonlinear
estimates in Sections~\ref{sec:short} and \ref{sec:long}.
Section~\ref{sec:instability} is devoted to the proof of
Theorem~\ref{thm:instability}.

\section{Energy estimates and proof of Theorem~\ref{thm:main}}\label{sec:energy}

We use the Fourier variables of the original coordinates throughout
the proof of the estimates. 
We use the corresponding normalized $L^2$ norm in physical space.
The same letter denotes a Fourier multiplier and its symbol. We write
$D=-i\nabla$, $|D_x|^\alpha$ for the multiplier with symbol
$|k|^\alpha$, and $v(0,\xi)=0$. The implicit constants in
$\lesssim$ may depend on $s$ but are independent of $t$ and $\nu$.
We fix
\begin{equation}\label{constants}
 \sigma=\min\{s,5/6\},\qquad T_0=\nu^{-1/5},\qquad
 \nu^{-\beta(s)}=T_0^{5/2-\sigma}=\nu^{-1/2}T_0^{-\sigma}.
\end{equation}
We often write $\beta$ for $\beta(s)$. The distinction between $s$
and $\sigma$ is used only to estimate the nonlinear terms. The energy
always controls $s$ derivatives.

\subsection{Construction of the multipliers}
We use a variant of the linear multipliers in \cite{DWZ,WZ}.
For $k\ne0$, let
\begin{equation}\label{angles}
 b_k=|k|+\nu^{-1/3}|k|^{1/3},\qquad
 M_1=\arctan\frac{\sgn(k)\xi}{b_k},\qquad
 M_2=\arctan\frac{\xi}{k}.
\end{equation}
We set $M_1=M_2=0$ for $k=0$. The term $|k|$ in $b_k$ gives
$|\partial_\xi M_1|\le |k|^{-1}$ even for $|k|>\nu^{-1/2}$,
where horizontal dissipation suffices. For later use put
\[
 d(k,\xi)=\nu(k^2+\xi^2)+\nu^{1/3}|k|^{2/3}
                    +v(k,\xi)^2 .
\]

In the short time interval $0\le t\le T_0$ take an even function
$\chi\in C_c^\infty(\R)$, $0\le\chi\le1$, equal to one on $[-1,1]$
and supported in $[-2,2]$. We define
\begin{equation}\label{shortM}
 S(k,\xi)=\left(5+\chi\left(\frac{\xi}{T_0 k}\right)(M_1+M_2)\right)^{1/2},
 \qquad \M=S\Lt^s ,
\end{equation}
with $S(0,\xi)=\sqrt5$.

In the long time interval $t\ge T_0$ set
\begin{equation}\label{longM}
 \begin{split}
 M&=5+M_1+M_2+M_3,\qquad
 A(t,k)=\exp\big(\delta\nu^{1/3}(t-T_0)\ind_{k\ne0}\big),\\
 H(t,k,\xi)&=\Lt(k,\xi)^s+
              |k|^s\big(\delta\nu^{1/3}(t-T_0)|k|^{2/3}\big)^5,\qquad
 \M=A\sqrt M\,H .
 \end{split}
\end{equation}
Here $M_3$ is given by \eqref{M3} and $\delta>0$ will be fixed in
Lemma~\ref{lem:linear}. We use the left and right definitions separately
at $T_0$. There $\M(T_0-,k,\xi)\approx\M(T_0+,k,\xi)\approx\Lambda_{T_0}(k,\xi)^s$.
All the multipliers defining $\M$ are real and invariant under
$(k,\xi)\mapsto(-k,-\xi)$.

\begin{lemma}\label{lem:symbol}
Let $\Upsilon=(-\partial_t+k\partial_\xi)M_3$. Then
\begin{equation}\label{ups}
 \Upsilon(t,k,\xi)=\sum_{\ell\ne0}
 \frac{1}{|\ell|(|\ell|+\la k-\ell\ra)}
 \left\la\frac{\xi+t(k-\ell)}{|\ell|+\la k-\ell\ra}\right\ra^{-4/3}.
\end{equation}
Moreover,
\begin{equation}\label{M3b}
 0\le M_3+\Upsilon\lesssim1,\qquad
 |\partial_\xi M_3|\lesssim\la k\ra^{-1},\qquad
 |\partial_\xi\M(t,k,\xi)|\lesssim |k|^{-1}\M(t,k,\xi)
 \quad(k\ne0),
\end{equation}
where the last estimate holds on both time intervals.
\end{lemma}

\begin{proof}
Since $\phi$ is bounded, the series for $M_3$ converges uniformly.
Applying $-\partial_t+k\partial_\xi$ to $\xi+t(k-\ell)$ gives $\ell$.
The differentiated series in \eqref{ups} is dominated by
$\sum_{\ell\ne0}\ell^{-2}$. Also
\[
 |\partial_\xi M_3|\le
 \sum_{\ell\ne0}\frac{1}{\ell^2(|\ell|+\la k-\ell\ra)}
 \lesssim \frac1{\la k\ra}.
\]
These bounds justify differentiation, for instance by first taking
finite sums. Since $|M_1|+|M_2|\le\pi$, we have $S\approx1$ and
$M\approx1$. The last assertion follows by differentiating
\eqref{shortM} and \eqref{longM}, using
$|\partial_\xi M_j|\le |k|^{-1}$ for $j=1,2$ and
$|\partial_\xi\Lt^s|\le s\Lt^s/|k|$.
\end{proof}

\begin{lemma}\label{lem:linear}
There exist constants $\delta,c_0,C_0>0$ such that
\begin{align}
 2\nu(k^2+\xi^2)\M^2+(-\partial_t+k\partial_\xi)\M^2
 &\ge (c_0d-C_0T_0^{-1})\M^2,
       &&0<t<T_0, \label{linshort}\\
 2\nu(k^2+\xi^2)\M^2+(-\partial_t+k\partial_\xi)\M^2
 &\ge c_0(d+\Upsilon)\M^2,
       &&t>T_0. \label{linlong}
\end{align}
\end{lemma}

\begin{proof}
We have $(-\partial_t+k\partial_\xi)\Lt=0$. For $k\ne0$,
\[
 k\partial_\xi M_2=v^2,\qquad
 k\partial_\xi M_1=\frac{|k|}{b_k}\left\la\frac{\xi}{b_k}\right\ra^{-2}.
\]
Set $a=\nu^{1/3}|k|^{2/3}$. If $a\ge1$, then $\nu k^2=a^3\ge a$.
If $a<1$ and $|\xi|\le b_k$, we have
$k\partial_\xi M_1\ge a/(2+2a)$. For $|\xi|>b_k$ we use
$\nu\xi^2\ge a$. Hence for all $k$,
\begin{equation}\label{linbase}
 \nu(k^2+\xi^2)+k\partial_\xi(M_1+M_2)\gtrsim d(k,\xi).
\end{equation}

For \eqref{linshort}, differentiating $\chi$ costs at most $C/T_0$.
Where $|\xi|\ge T_0|k|$ and $k\ne0$, we have $v^2\le T_0^{-2}$
and $\nu\xi^2\ge T_0^2a^3$. Thus $a\le T_0^{-1}+\nu\xi^2$.
Together with \eqref{linbase} on $|\xi|\le T_0|k|$, this gives
\eqref{linshort}. At $k=0$ only the viscous term is needed.

For \eqref{linlong}, it follows from \eqref{linbase} that
\[
 2\nu(k^2+\xi^2)M+(-\partial_t+k\partial_\xi)M
 \gtrsim d+\Upsilon .
\]
With $x=\delta(t-T_0) a$, the inequality $x^4\le1+x^5$ gives
\[
 0\le(\partial_t-k\partial_\xi)H
       =5\delta a|k|^sx^4\le5\delta aH,\qquad
 0\le\partial_t A\le\delta a A .
\]
Since $M$ is bounded independently of $\delta$, taking $\delta$
sufficiently small proves \eqref{linlong}.
\end{proof}

\subsection{Energy inequality}
For either definition of $\M$ write
\begin{equation}\label{energy}
 E(t)=\|\M\omega\|_2,\qquad
 \D(t)=\|\sqrt d\,\M\omega\|_2^2+
 \begin{cases}
 0,&0\le t\le T_0,\\
 \|\sqrt\Upsilon\,\M\omega\|_2^2,&t>T_0 .
 \end{cases}
\end{equation}
The value assigned to $\D$ at $T_0$ will not matter.
We first work with smooth solutions. Since $y\partial_x$ has Fourier
representation $-k\partial_\xi$, Plancherel's identity gives
\begin{align*}
 \frac{d}{dt}E^2+
 \sum_k\int_\R
 \left(2\nu(k^2+\xi^2)\M^2+(-\partial_t+k\partial_\xi)\M^2\right)
       |\wh\omega(k,\xi)|^2\dd\xi=-2\I,
\end{align*}
where, by the divergence-free condition,
\begin{equation}\label{comm}
 \I=\Re\la \M(u\cdot\nabla\omega),\M\omega\ra
    =\Re\la [\M,u\cdot\nabla]\omega,\M\omega\ra .
\end{equation}
Thus on either open time interval we have
\begin{equation}\label{energy-ineq}
 \frac{d}{dt}E^2+c_0\D
 \le C_0 T_0^{-1}\ind_{t<T_0}E^2+2|\I|.
\end{equation}
The following two propositions are the main estimates of the paper.

\begin{proposition}\label{prop:short}
For $0\le t<T_0$, the multiplier \eqref{shortM} satisfies
\begin{equation}\label{nlshort}
 |\I|\le C\nu^{-\beta} E\big(\D+T_0^{-1}E^2\big).
\end{equation}
\end{proposition}

\begin{proposition}\label{prop:long}
For $t>T_0$, the multiplier \eqref{longM} satisfies
\begin{equation}\label{nllong}
 |\I|\le C\nu^{-\beta} E\D .
\end{equation}
\end{proposition}

Since $u_{\rm in}\in L^2$ is divergence free and $\omega_{\rm in}\in H^s$,
we have $u_{\rm in}\in H^{s+1}$. For fixed $\nu>0$, standard parabolic
theory in the coordinates $(x-ty,y)$ gives local well-posedness in
$H^{s+1}$ and smoothing for positive times. The usual two-dimensional
energy and enstrophy estimates yield global continuation. In particular,
the additional horizontal weight in \eqref{longM}, which vanishes at
$T_0>0$, requires no extra regularity of the initial data. We may thus
prove the estimates for smooth Fourier truncations of $u_{\rm in}$
and pass to the limit on each finite time interval by continuous
dependence and weak lower semicontinuity.

\begin{proof}[Proof of Theorem~\ref{thm:main} assuming
Propositions~\ref{prop:short} and \ref{prop:long}]
Choose $\kappa>0$ so small that $2C\kappa\le c_0/2$ in both
propositions. As long as $E\le\kappa\nu^\beta$, we have
\begin{equation}\label{boot}
 (E^2)' +\tfrac12c_0\D\le C T_0^{-1}\ind_{t<T_0}E^2 .
\end{equation}
Since $E(0)\lesssim\eps$, Gronwall's inequality gives, for every
$T\le T_0$ on which the bootstrap assumption holds,
\[
 \sup_{0\le t\le T}E(t)^2+\int_0^T\D(t)\dd t\le C_1\eps^2 .
\]
For $\sqrt{C_1}\eps_0<\kappa/2$, continuity gives the estimate up to
$T_0$ with the short time weight. Since $E(T_0+)\le C E(T_0-)$,
decreasing $\eps_0$ if necessary gives
$E(T_0+)\le(\kappa/2)\nu^\beta$. On the second interval \eqref{boot}
implies that $E$ is nonincreasing as long as $E\le\kappa\nu^\beta$.
Thus the estimate continues for all $t>T_0$ and
\[
 \sup_{t>T_0}E(t)^2+\int_{T_0}^\infty\D(t)\dd t\le C_2\eps^2 .
\]

Since $\nu^{1/3}T_0\le1$, on both intervals
\[
 \M(t,k,\xi)\gtrsim
 e^{\delta\nu^{1/3}t\ind_{k\ne0}}\Lt(k,\xi)^s .
\]
This yields \eqref{stability}. Moreover,
$|k|\,|\wh u(k,\xi)|=v(k,\xi)|\wh\omega(k,\xi)|$.
The $v^2$ term in \eqref{energy} gives \eqref{damping}.
\end{proof}

\section{Fourier estimates}\label{sec:fourier}

We write $(\ell,\eta)$ for the frequency of the velocity and
$(k',\zeta)$ for that of the differentiated vorticity. The output
frequency is $(k,\xi)=(\ell+k',\eta+\zeta)$. In particular, at fixed
$(k,\xi)$ we have $k'=k-\ell$ and $\zeta=\xi-\eta$. We use
$\Lt(\ell,\eta)=\la\ell,\eta+t\ell\ra$ to measure Sobolev regularity,
whereas the Biot--Savart law involves the physical frequency
$(\ell^2+\eta^2)^{1/2}$. All Fourier norms are taken with counting
measure in the horizontal variable and Lebesgue measure in the
vertical variable. We suppress $t$ in the arguments of $\M$, $H$
and $F$ when there is no ambiguity.

\subsection{Two convolution estimates}
For $\ell\ne0$, the Fourier transform of $u_{\nq}\cdot\nabla\omega$
involves the product
\[
 \frac{\eta k'-\ell\zeta}{\ell^2+\eta^2}\,
 \wh\omega(\ell,\eta)\wh\omega(k',\zeta).
\]
In absolute value, the multiplier is bounded by
\[
 \frac{|k'|+v(\ell,\eta)|\zeta|}{\sqrt{\ell^2+\eta^2}} .
\]
We first consider how to sum the factor $(\ell^2+\eta^2)^{-1/2}$
after distributing the Sobolev weights. The derivatives in the
numerator will be treated in Section~\ref{sec:common} and in the
proofs of Propositions~\ref{prop:short} and \ref{prop:long}.

\smallskip
\noindent\emph{The transport term.}
When the output weight is estimated by the weight on the
differentiated vorticity, we retain a factor
$\Lt(\ell,\eta)^{-\sigma}$ on the velocity. We then put the
velocity factor in Fourier $L^1$ and the other two factors in
$L^2$. For instance, by Cauchy--Schwarz,
\[
 \sum_{\ell\ne0}\int_\R
 \frac{|f(\ell,\eta)|}{\sqrt{\ell^2+\eta^2}\,\Lt(\ell,\eta)^\sigma}
 \dd\eta
 \le
 \left\|\frac{\ind_{\ell\ne0}}
 {\sqrt{\ell^2+\eta^2}\,\Lt(\ell,\eta)^\sigma}\right\|_2\|f\|_2 .
\]
Lemma~\ref{lem:shell} gives two ways to gain the factor
$T_0^{-\sigma}$ needed in \eqref{constants}. For $t\le T_0$,
\eqref{largeP} gives it on $\Lt(\ell,\eta)>T_0$; on the complementary
region we use the commutator, whose two coefficients are estimated
in \eqref{smallP}. For $t\ge T_0$, \eqref{mix} gives the gain on
all velocity frequencies at once.

\begin{lemma}\label{lem:shell}
Let $0<\sigma<1$. For $t\ge0$ and $N\ge1$ we have
\begin{align}
 \left\|\frac{\ind_{\ell\ne0,\,N\le\Lt(\ell,\eta)<2N}}
 {\sqrt{\ell^2+\eta^2}}\right\|_2
 &\lesssim1, \label{shell}\\
 \left\|\frac{\ind_{\ell\ne0}}
 {\sqrt{\ell^2+\eta^2}\,\Lt(\ell,\eta)^\sigma}\right\|_2
 &\lesssim_\sigma \la t\ra^{-\sigma}. \label{mix}
\end{align}
Moreover, for $T\ge1$,
\begin{align}
 \left\|\frac{\ind_{\ell\ne0,\,\Lt(\ell,\eta)>T}}
 {\sqrt{\ell^2+\eta^2}\,\Lt(\ell,\eta)^\sigma}\right\|_2
 &\lesssim_\sigma T^{-\sigma},\label{largeP}\\
 \left\|\ind_{\ell\ne0,\,\Lt(\ell,\eta)\le T}
 \left(\frac1{\Lt(\ell,\eta)^\sigma}
 +\frac{\Lt(\ell,\eta)^{1-\sigma}}{\sqrt{\ell^2+\eta^2}}\right)
 \right\|_2 &\lesssim_\sigma T^{1-\sigma}. \label{smallP}
\end{align}
\end{lemma}
\begin{proof}
The change of variables $\eta=\ell z$ gives, for $\ell\ne0$,
\[
 \int_\R\frac{f(\ell,\eta)}{\ell^2+\eta^2}\dd\eta
 =\frac1{|\ell|}\int_\R\frac{f(\ell,\ell z)}{\la z\ra^2}\dd z ,
 \qquad
 |\ell|\la z+t\ra\le\Lt(\ell,\ell z)
 \le\sqrt2|\ell|\la z+t\ra .
\]
At fixed $z$, the condition $N\le\Lt(\ell,\ell z)<2N$ implies
\[
 \frac{N}{\sqrt2\la z+t\ra}\le|\ell|<\frac{2N}{\la z+t\ra}.
\]
The sum of $1/|\ell|$ over this interval is uniformly bounded.
Integrating against $\la z\ra^{-2}\dd z$ proves \eqref{shell}.
For \eqref{mix} the square of the left hand side is bounded by
\[
 \sum_{\ell\ne0}|\ell|^{-1-2\sigma}
 \int_\R\frac{\dd z}{\la z\ra^2\la z+t\ra^{2\sigma}} .
\]
On $|z+t|\ge t/2$ the integral is $O(\la t\ra^{-2\sigma})$.
On the complement, for $t\ge2$ it is bounded by
$Ct^{-2}\int_{|w|\le t/2}\la w\ra^{-2\sigma}\dd w
\lesssim_\sigma t^{-2\sigma}$, also when $\sigma=1/2$.
The case $t<2$ is immediate. Finally the measure of
$\{(\ell,\eta):\Lt(\ell,\eta)<2N\}$ is at most $CN^2$ by translation
in $\eta$. Summing \eqref{shell} and this volume bound over dyadic
$N$ proves \eqref{largeP} and \eqref{smallP}.
\end{proof}

\smallskip
\noindent\emph{The reaction term.}
When the output weight is estimated by the weight on the velocity,
the remaining Sobolev factor is instead $\Lt(k',\zeta)^{-\sigma}$.
The preceding $L^1$ argument fails, since
$\sum_{\ell\ne0}\int_\R(\ell^2+\eta^2)^{-1}\dd\eta
=\pi\sum_{\ell\ne0}|\ell|^{-1}=\infty$.
We localize the differentiated vorticity to
$N\le\Lt(k',\zeta)<2N$ and keep the output $(k,\xi)$ fixed.
The restriction on $(k-\ell,\xi-\eta)$ then limits the range of
$\ell$ in the harmonic sum.

At short times the reaction region satisfies
$\Lt(\ell,\eta)>\Lt(k',\zeta)$, so that $\Lt(\ell,\eta)\ge N$.
This gives \eqref{productS} without a logarithmic loss. At long
times the horizontal weight in \eqref{longM} prevents us from
assuming this ordering. We use \eqref{productL} for
$\Lt(k',\zeta)>T_0$; the logarithm is summable over dyadic $N$ with
the factor $N^{-\sigma}$. For $\Lt(k',\zeta)\le T_0$ at long times,
the large vertical derivative requires the separate estimate in
Lemma~\ref{lem:reaction}.

\begin{lemma}\label{lem:young}
Let $N\ge1$, $t\ge0$ and $f,g,h$ be nonnegative functions in
$L^2(\Z\times\R)$. Then
\begin{equation}\label{productS}
 \sum_{\ell\ne0}\sum_{k'\in\Z}
 \iint_{\substack{\Lt(\ell,\eta)\ge N\\\Lt(k',\zeta)\le 2N}}
 \frac{f(\ell,\eta)g(k',\zeta)h(\ell+k',\eta+\zeta)}
 {\sqrt{\ell^2+\eta^2}}\dd\eta\dd\zeta
 \lesssim\|f\|_2\|g\|_2\|h\|_2 .
\end{equation}
Without the lower bound on $\Lt(\ell,\eta)$, we have
\begin{equation}\label{productL}
 \begin{aligned}
 &\sum_{\ell\ne0}\sum_{k'\in\Z}
 \iint_{\Lt(k',\zeta)\le 2N}
 \frac{f(\ell,\eta)g(k',\zeta)h(\ell+k',\eta+\zeta)}
 {\sqrt{\ell^2+\eta^2}}\dd\eta\dd\zeta\\
 &\hspace{25mm}\lesssim
 \left(\log\left(2+\frac{N}{\la t\ra}\right)\right)^{1/2}
 \|f\|_2\|g\|_2\|h\|_2 .
 \end{aligned}
\end{equation}
\end{lemma}
\begin{proof}
Apply Cauchy--Schwarz in $(\ell,\eta,k',\zeta)$, placing
$f(\ell,\eta)g(k',\zeta)$ in the first factor. In the second factor
change variables from $(k',\zeta)$ to $(k,\xi)=(\ell+k',\eta+\zeta)$.
For \eqref{productL} the square of this factor is
\[
 \sum_{k\in\Z}\int_\R h(k,\xi)^2
 \left(\sum_{\ell\ne0}\int_{\Lt(k-\ell,\xi-\eta)\le2N}
       \frac{\dd\eta}{\ell^2+\eta^2}\right)\dd\xi .
\]
For \eqref{productS} the inner integral has the additional restriction
$\Lt(\ell,\eta)\ge N$. It suffices to bound the expression in
parentheses uniformly in $(k,\xi)$.

Again write $\eta=\ell z$. At fixed $z$ the two conditions
\[
 |k-\ell|\le2N,\qquad |\xi+kt-\ell(z+t)|\le2N
\]
restrict $\ell$ to an interval of length at most $CN/\la z+t\ra$.
If $\Lt(\ell,\ell z)\ge N$, then $|\ell|\ge N/(\sqrt2\la z+t\ra)$.
Consequently the sum of $1/|\ell|$ on this interval, omitting zero,
is bounded by an absolute constant. Without the lower bound on
$|\ell|$ the sum is bounded by $C\log(2+N/\la z+t\ra)$. Since
$\la t\ra\lesssim\la z\ra\la z+t\ra$ and
$\la z\ra^{-2}\log\la z\ra$ is integrable, we obtain
\[
 \int_\R\log\left(2+\frac{N}{\la z+t\ra}\right)
                   \frac{\dd z}{\la z\ra^2}
 \lesssim\log\left(2+\frac{N}{\la t\ra}\right).
\]
This proves both assertions.
\end{proof}

\subsection{The commutator with the zero mode}
We split $\I=\I_0+\I_{\nq}$ according to the horizontal frequency
of the velocity in \eqref{comm}. Write
\[
 F(k,\xi)=\M(t,k,\xi)|\wh\omega(t,k,\xi)|,\qquad E=\|F\|_2.
\]
Since $u^2_0=0$, the first term is
$\I_0=\Re\la[\M,u^1_0\partial_x]\omega,\M\omega\ra$.

\begin{lemma}\label{lem:zero}
On both time intervals,
\[
 |\I_0|\lesssim E\||D_x|^{1/4}\M\omega\|_2^2
       \lesssim \nu^{-1/3}E\D .
\]
\end{lemma}
\begin{proof}
For $\ell=0$, $k'=k\ne0$ and $\eta\ne0$ we claim that
\begin{equation}\label{zero-comm}
 \frac{|k|\,|\M(k,\xi)-\M(k,\xi-\eta)|}{|\eta|\M(0,\eta)\M(k,\xi-\eta)}
      \lesssim\min\{1,|k|/|\eta|\}.
\end{equation}
If $|\eta|\le |k|$, integrate the logarithmic derivative bound
\eqref{M3b} on the segment from $\xi-\eta$ to $\xi$. For $0\le\tau\le1$
we have $\M(k,\xi-\tau\eta)\approx\M(k,\xi-\eta)$, and
$|\M(k,\xi)-\M(k,\xi-\eta)|\lesssim|\eta|\M(k,\xi-\eta)/|k|$.
For $|\eta|>|k|$, since $\Lt(k,\xi)\le\Lt(k,\xi-\eta)+\la\eta\ra$ and
the polynomial correction in \eqref{longM} is independent of $\xi$,
\[
 \M(k,\xi)\lesssim\M(k,\xi-\eta)+A(t,k)\la\eta\ra^s
                  \lesssim\M(0,\eta)\M(k,\xi-\eta).
\]
Here and below $A=1$ on the first interval. This proves \eqref{zero-comm}.

By $|\wh u^1_0(\eta)|=|\wh\omega_0(\eta)|/|\eta|$ and
\eqref{zero-comm}, integrating first in $\xi$ yields
\begin{align*}
 |\I_0|&\lesssim\sum_{k\ne0}\|F(k,\cdot)\|_2^2
                \int_\R \min\{1,|k|/|\eta|\}F(0,\eta)\dd\eta\\
 &\lesssim\|F(0,\cdot)\|_2\sum_{k\ne0}|k|^{1/2}\|F(k,\cdot)\|_2^2 .
\end{align*}
The last inequality follows by Cauchy--Schwarz in $\eta$.
Now $|k|^{1/2}\le |k|^{2/3}$ for $k\in\Z$, and the conclusion
follows from \eqref{energy}.
\end{proof}

\subsection{The nonzero modes and horizontal dissipation}\label{sec:common}
We now apply the Biot--Savart bound at the beginning of this section
to the commutator \eqref{comm}. With $k=\ell+k'$ and $\xi=\eta+\zeta$,
\begin{equation}\label{nonzero}
 \begin{aligned}
 |\I_{\nq}|\le
 &\sum_{\ell\ne0}\sum_{k'\in\Z}\iint_{\R^2}
 \frac{|\M(k,\xi)-\M(k',\zeta)|}{\M(\ell,\eta)\M(k',\zeta)}
 \frac{|k'|+v(\ell,\eta)|\zeta|}{\sqrt{\ell^2+\eta^2}}\\
 &\hspace{27mm}\times F(\ell,\eta)F(k',\zeta)F(k,\xi)\dd\eta\dd\zeta .
 \end{aligned}
\end{equation}
Here we used the cancellation in \eqref{comm} before separating the
two components of $u_{\nq}$.

We record how the two derivatives in \eqref{nonzero} will be
estimated at high frequencies. First,
\begin{equation}\label{interpolation}
 \sqrt\nu\,|k|\le \nu^{1/3}|k|^{2/3}+\nu k^2.
\end{equation}
Indeed, putting $a=\nu^{1/3}|k|^{2/3}$ reduces this to
$a^{3/2}\le a+a^3$. Interpolating the enhanced dissipation with
the horizontal viscous dissipation in this way gives
\begin{equation}\label{expenses}
 \||k|^{1/2}F\|_2^2+\|vF\|_2\|\xi F\|_2
             \lesssim\nu^{-1/2}\D.
\end{equation}
Here $\||k|^{1/2}F\|_2$ denotes the $L^2$ norm of
$(k,\xi)\mapsto |k|^{1/2}F(k,\xi)$. Since $k'=k-\ell$,
\begin{equation}\label{split}
 |k'|\le |k'|^{1/2}(|\ell|^{1/2}+|k|^{1/2}).
\end{equation}
Suppose that a nonnegative kernel $b(\ell,\eta,k',\zeta)$ satisfies
\[
 \sum_{\ell\ne0}\sum_{k'\in\Z}\iint_{\R^2}
 b(\ell,\eta,k',\zeta)f(\ell,\eta)g(k',\zeta)h(\ell+k',\eta+\zeta)
 \dd\eta\dd\zeta\le C_b\|f\|_2\|g\|_2\|h\|_2
\]
for all nonnegative $f,g,h$. Then
\begin{equation}\label{high}
 \begin{aligned}
 &\sum_{\ell\ne0}\sum_{k'\in\Z}\iint_{\R^2}
 b(\ell,\eta,k',\zeta)\big(|k'|+v(\ell,\eta)|\zeta|\big)\\
 &\qquad\qquad\times F(\ell,\eta)F(k',\zeta)F(\ell+k',\eta+\zeta)
 \dd\eta\dd\zeta\lesssim C_b\nu^{-1/2}E\D .
 \end{aligned}
\end{equation}
In fact, by \eqref{split} the horizontal term is bounded by
$2C_b E\||k|^{1/2}F\|_2^2$, and the vertical term by
$C_b E\|vF\|_2\|\xi F\|_2$. In the applications below the bound
$C_b\lesssim T_0^{-\sigma}$, after summation in the dyadic frequency
when necessary, gives the factor $\nu^{-\beta}$ by \eqref{constants}.

\section{Short time estimates}\label{sec:short}

We first explain the role of the cutoff in \eqref{shortM}. The
horizontal and vertical derivatives in \eqref{nonzero} require
different bounds on the same difference of multipliers.

\begin{lemma}\label{lem:S}
For $k,\ell\in\Z$ and $\xi,\eta\in\R$, we have
\begin{equation}\label{Sdiff}
 \begin{aligned}
 |k-\ell|\,|S(k,\xi)-S(k-\ell,\xi-\eta)|
 &\lesssim \sqrt{\ell^2+\eta^2},\\
 \sqrt{(k-\ell)^2+(\xi-\eta)^2}\,|S(k,\xi)-S(k-\ell,\xi-\eta)|
 &\lesssim T_0\sqrt{\ell^2+\eta^2}.
 \end{aligned}
\end{equation}
\end{lemma}
\begin{proof}
Extend $k$ to a real variable in \eqref{angles} and \eqref{shortM}.
Since $|b'_k|\le b_k/|k|$ and $|r|/(1+r^2)\le1$, both angular
multipliers have gradient bounded by $C/|k|$ for $k\ne0$.
The cutoff has the same bound, and $\nabla S$ vanishes unless
$|\xi|\le 2T_0|k|$. It follows that
\[
 |\nabla S(k,\xi)|\lesssim |k|^{-1},\qquad
 |\nabla S(k,\xi)|\lesssim T_0(k^2+\xi^2)^{-1/2}.
\]
The second bound extends across $k=0$ away from the origin, where
$S$ is locally constant. Set $k'=k-\ell$ and $\zeta=\xi-\eta$.
For the first inequality in \eqref{Sdiff}, use boundedness of $S$
if $|\ell|\ge |k'|/2$. Otherwise the horizontal frequency along the
segment from $(k',\zeta)$ to $(k,\xi)$ has modulus at least $|k'|/2$,
and we integrate the first gradient bound along this segment.
For the second inequality use boundedness if
$\sqrt{\ell^2+\eta^2}\ge\frac12\sqrt{(k')^2+\zeta^2}$. Otherwise
the distance of the segment from the origin is at least
$\frac12\sqrt{(k')^2+\zeta^2}$ and the second gradient bound applies.
\end{proof}

\begin{proof}[Proof of Proposition~\ref{prop:short}]
By Lemma~\ref{lem:zero} it suffices to estimate \eqref{nonzero}.
Throughout the proof $k=\ell+k'$ and $\xi=\eta+\zeta$.

\smallskip
\noindent\emph{Step 1. The transport term:
$\Lt(\ell,\eta)\le\Lt(k',\zeta)$.}
In this region $\Lt(k,\xi)\le2\Lt(k',\zeta)$, so that
\[
 \frac{|\M(k,\xi)-\M(k',\zeta)|}{\M(\ell,\eta)\M(k',\zeta)}
 \lesssim\Lt(\ell,\eta)^{-\sigma}.
\]
If $\Lt(\ell,\eta)>T_0$, Cauchy--Schwarz and \eqref{largeP} give
\[
 \left\|\frac{\ind_{\ell\ne0,\,\Lt(\ell,\eta)>T_0}\,f(\ell,\eta)}
 {\sqrt{\ell^2+\eta^2}\,\Lt(\ell,\eta)^\sigma}
 \right\|_1\lesssim T_0^{-\sigma}\|f\|_2 .
\]
Young's inequality and \eqref{high} now bound this contribution by
$C\nu^{-\beta}E\D$.

If $\Lt(\ell,\eta)\le T_0$, we retain the difference of the
multipliers. Since $|\Lt(k,\xi)-\Lt(k',\zeta)|\le\Lt(\ell,\eta)$,
\[
 |\Lt(k,\xi)^s-\Lt(k',\zeta)^s|
 \lesssim_s\Lt(\ell,\eta)\Lt(k',\zeta)^{s-1}.
\]
Indeed, if $\Lt(\ell,\eta)\le\Lt(k',\zeta)/2$, apply the mean value
theorem, and otherwise use $\Lt(k,\xi)\le2\Lt(k',\zeta)$. Thus
\eqref{shortM} gives
\[
 \frac{|\M(k,\xi)-\M(k',\zeta)|}{\M(\ell,\eta)\M(k',\zeta)}
 \lesssim\frac{1}{\Lt(\ell,\eta)^\sigma}
 \left(|S(k,\xi)-S(k',\zeta)|+\frac{\Lt(\ell,\eta)}{\Lt(k',\zeta)}\right).
\]
For the difference of $S$ we use \eqref{Sdiff}, first with $|k'|$
and then with $|\zeta|\le\sqrt{(k')^2+\zeta^2}$. For the ratio of
Sobolev weights we use $|k'|\le\Lt(k',\zeta)$ and
$|\zeta|\le(1+t)\Lt(k',\zeta)\le2T_0\Lt(k',\zeta)$. We conclude that
\begin{equation}\label{short-difference}
 \begin{aligned}
 &\frac{|\M(k,\xi)-\M(k',\zeta)|}{\M(\ell,\eta)\M(k',\zeta)}
 \frac{|k'|+v(\ell,\eta)|\zeta|}{\sqrt{\ell^2+\eta^2}}\\
 &\qquad\lesssim
 \left(\frac1{\Lt(\ell,\eta)^\sigma}
 +\frac{\Lt(\ell,\eta)^{1-\sigma}}{\sqrt{\ell^2+\eta^2}}\right)
 \big(1+T_0v(\ell,\eta)\big).
 \end{aligned}
\end{equation}
At fixed $(\ell,\eta)$, Cauchy--Schwarz gives
\[
 \sum_{k'\in\Z}\int_\R F(k',\zeta)F(\ell+k',\eta+\zeta)\dd\zeta\le E^2 .
\]
The first parenthesis on the right of \eqref{short-difference} has
$L^2_{\ell,\eta}$ norm at most $CT_0^{1-\sigma}$ in this region by
\eqref{smallP}. Applying Cauchy--Schwarz in $(\ell,\eta)$ gives
\begin{equation}\label{short-low}
 CT_0^{1-\sigma} E^2\big(E+T_0\|vF\|_2\big).
\end{equation}

\smallskip
\noindent\emph{Step 2. The reaction term:
$\Lt(\ell,\eta)>\Lt(k',\zeta)$.}
Now $\Lt(k,\xi)\le2\Lt(\ell,\eta)$ and
\[
 \frac{|\M(k,\xi)-\M(k',\zeta)|}{\M(\ell,\eta)\M(k',\zeta)}
 \lesssim\Lt(k',\zeta)^{-\sigma}.
\]
Decompose into the regions $N\le\Lt(k',\zeta)<2N$, $N=2^j$,
$j\ge0$. Since $\Lt(\ell,\eta)\ge N$ on each such region,
\eqref{productS} applies. If $\Lt(k',\zeta)\le T_0$, then $|k'|\le2N$
and $|\zeta|\le4T_0N$. Taking $g=h=F$ and using $f=F$ for the
horizontal term and $f=vF$ for the vertical term, we obtain
\[
 C\sum_{N\le T_0}N^{1-\sigma}E^2\big(E+T_0\|vF\|_2\big)
 \lesssim T_0^{1-\sigma}E^2\big(E+T_0\|vF\|_2\big).
\]
If $\Lt(k',\zeta)>T_0$, we apply \eqref{productS} and \eqref{high}
on each dyadic interval, retaining the derivatives on the factors
$F$. The resulting bound is
\[
 C\sum_{N>T_0/2}N^{-\sigma}\nu^{-1/2}E\D
 \lesssim T_0^{-\sigma}\nu^{-1/2}E\D=\nu^{-\beta}E\D .
\]
For an interval containing $T_0$, each estimate is applied only on
its corresponding part.

\smallskip
\noindent\emph{Step 3. Conclusion.}
It remains to estimate \eqref{short-low}. Since
$T_0^{5/2-\sigma}=\nu^{-\beta}$,
\[
 T_0^{2-\sigma}E^2\|vF\|_2
 =\nu^{-\beta} E\,(T_0^{-1/2}E)\|vF\|_2
 \lesssim \nu^{-\beta} E\big(T_0^{-1}E^2+\D\big).
\]
Also $T_0^{1-\sigma}\le \nu^{-\beta}T_0^{-1}$.
Combining the bounds proves \eqref{nlshort}.
\end{proof}

\section{Long time estimates}\label{sec:long}

In this section $t\ge T_0$. The estimate \eqref{mix} allows us to
bound the transport term without differentiating $M_3$ in its
horizontal variable. The main issue is the reaction term when the
differentiated vorticity is supported in $\Lt(k',\zeta)\le T_0$.

\subsection{Estimate of the reaction term}
We first establish the bound which relates the polynomial correction
in $H$ to the derivative of $M_3$.

\begin{lemma}\label{lem:reaction}
For $k'\in\Z$ and $\zeta\in\R$ satisfying $\Lt(k',\zeta)\le T_0$,
\begin{equation}\label{kernel-est}
 \frac{T_0|k'|+|\zeta|}{H(t,k',\zeta)}
 \lesssim \nu^{-\beta}
        \frac{\la k'\ra^{1/6}}{\la k',\zeta+tk'\ra^{2/3}} .
\end{equation}
Moreover, for each $k\in\Z$ and $\xi\in\R$,
\begin{equation}\label{echo-est}
 \sum_{\ell\ne0}\int_\R
 \frac{1}{\ell^2+\eta^2}
 \frac{\la k-\ell\ra^{1/3}}{\la k-\ell,\xi-\eta+t(k-\ell)\ra^{4/3}}\dd\eta
 \lesssim \Upsilon(t,k,\xi).
\end{equation}
The first estimate includes $k'=0$. The second holds also for $k=0$
and includes the term $\ell=k$ when $k\ne0$.
\end{lemma}

\begin{proof}
Put $w=\zeta+tk'$ and $B=\la k',w\ra$. As $B\le T_0$,
\[
 T_0|k'|+|\zeta|\le |w|+2T_0|k'|+(t-T_0)|k'|
                    \le3T_0\la k'\ra+(t-T_0)|k'|.
\]
Using $H\ge B^\sigma$ and \eqref{constants}, we have
\begin{equation}\label{initialpart}
 \nu^\beta\frac{T_0\la k'\ra}{B^\sigma}
 =\frac{\la k'\ra^{1/6}}{B^{2/3}}
   \left(\frac{\la k'\ra}{B}\right)^{5/6}
   \left(\frac B{T_0}\right)^{3/2-\sigma}
 \le\frac{\la k'\ra^{1/6}}{B^{2/3}}.
\end{equation}
It remains to consider $(t-T_0)|k'|$ for $k'\ne0$. Write
$x=\delta\nu^{1/3}(t-T_0)|k'|^{2/3}$. Since
$H\ge B^\sigma+|k'|^\sigma x^5$, we obtain
\begin{align}
 \nu^\beta\frac{(t-T_0)|k'|}{H}
 &\le \delta^{-1} T_0^{\sigma-5/6}
       \frac{|k'|^{1/3}x}{B^\sigma+|k'|^\sigma x^5} \notag\\
 &\le \delta^{-1} T_0^{\sigma-5/6}
                  |k'|^{1/3-\sigma/5} B^{-4\sigma/5}\notag\\
 &= \delta^{-1}\frac{|k'|^{1/6}}{B^{2/3}}
     \left(\frac{|k'|^{1/5}B^{4/5}}{T_0}\right)^{5/6-\sigma}
 \le \delta^{-1}\frac{|k'|^{1/6}}{B^{2/3}} . \label{taupart}
\end{align}
The second inequality follows by taking the weighted geometric mean of the
two terms in the denominator with exponents $4/5$ and $1/5$.
This proves \eqref{kernel-est}.

To prove \eqref{echo-est}, for $a>0$ denote
\[
 G_a(r)=a^{-1}\la r/a\ra^{-4/3}.
\]
We use the elementary inequality
\begin{equation}\label{convolution}
 (G_a*G_b)(r)\lesssim G_{a+b}(r),\qquad a,b>0.
\end{equation}
Indeed $\|G_a\|_1$ is independent of $a$. If $|r|\le2(a+b)$,
Young's inequality bounds the convolution by
$C\min(a^{-1},b^{-1})\lesssim G_{a+b}(r)$.
If $|r|>2(a+b)$, then either $|\eta|\ge |r|/2$ or
$|r-\eta|\ge |r|/2$. Bounding the corresponding factor pointwise
and integrating the other gives
\[
 (G_a*G_b)(r)\lesssim (a^{1/3}+b^{1/3})|r|^{-4/3}
                    \lesssim G_{a+b}(r).
\]
For each $\ell\ne0$ set $k'=k-\ell$ and $\zeta=\xi-\eta$.
Take $a=|\ell|$, $b=\la k'\ra$ and $r=\xi+tk'$. Since
\[
 \frac1{\ell^2+\eta^2}\le \frac1{|\ell|}G_{|\ell|}(\eta),
 \qquad
 \frac{\la k'\ra^{1/3}}{\la k',\zeta+tk'\ra^{4/3}}
       =G_{\la k'\ra}(r-\eta),
\]
the left hand side of \eqref{echo-est} is bounded by
\[
 C\sum_{\ell\ne0}\frac1{|\ell|}
 G_{|\ell|+\la k-\ell\ra}\big(\xi+t(k-\ell)\big)
 = C\Upsilon(t,k,\xi)
\]
by \eqref{ups}. This completes the proof.
\end{proof}

\begin{remark}
The power five in \eqref{longM} is chosen for convenience. With a
power $m>1$, the corresponding bound in \eqref{taupart} at
$\sigma=5/6$ would be a constant times
$|k'|^{1/3-5/(6m)}B^{-(5/6)(1-1/m)}$.
Its square is integrable in $w$ uniformly for $k'\ne0$ precisely when
$m>5/2$. The choice $m=5$ gives the simple exponent $4/3$ in
\eqref{convolution}.
\end{remark}

\subsection{Proof of the long time nonlinear estimate}
\begin{proof}[Proof of Proposition~\ref{prop:long}]
As before, Lemma~\ref{lem:zero} takes care of $\I_0$.
For $k=\ell+k'$ and $\xi=\eta+\zeta$ we have
\begin{equation}\label{twoterms}
 \frac{|\M(k,\xi)-\M(k',\zeta)|}{\M(\ell,\eta)\M(k',\zeta)}
 \lesssim\frac1{H(\ell,\eta)}+\frac1{H(k',\zeta)}.
\end{equation}
Indeed $A(t,k)\le A(t,\ell)A(t,k')$ and $M\approx1$. Moreover
$H(k,\xi)\lesssim H(\ell,\eta)+H(k',\zeta)$ by $\Lt(k,\xi)\le\Lt(\ell,\eta)+\Lt(k',\zeta)$
and $|k|^{s+10/3}\lesssim_s|\ell|^{s+10/3}+|k'|^{s+10/3}$.
The additional horizontal weight in $H$ need not respect the ordering
of $\Lt(\ell,\eta)$ and $\Lt(k',\zeta)$. We therefore estimate both terms of
\eqref{twoterms} on the whole frequency space.

\smallskip
\noindent\emph{Step 1. The term with $H(\ell,\eta)^{-1}$.}
Since $H(\ell,\eta)\ge\Lt(\ell,\eta)^\sigma$, it follows from \eqref{mix} that
\[
 \left\|\frac{\ind_{\ell\ne0}}{\sqrt{\ell^2+\eta^2}\,H(\ell,\eta)}\right\|_2
 \lesssim\la t\ra^{-\sigma}\le T_0^{-\sigma}.
\]
Young's inequality and \eqref{high} therefore bound this term by
$C\nu^{-\beta}E\D$, in view of \eqref{constants}.

\smallskip
\noindent\emph{Step 2. The term with $H(k',\zeta)^{-1}$ and $\Lt(k',\zeta)>T_0$.}
On $N\le\Lt(k',\zeta)<2N$ we have $H(k',\zeta)^{-1}\le N^{-\sigma}$.
Applying \eqref{productL} and \eqref{high} and summing in dyadic $N$,
we obtain
\[
 C\nu^{-1/2} E\D
 \sum_{N>T_0/2}N^{-\sigma}
       \left(\log\left(2+\frac{N}{T_0}\right)\right)^{1/2}
 \lesssim \nu^{-1/2} T_0^{-\sigma} E\D .
\]
The strict inequality $\sigma>0$ is used here.

\smallskip
\noindent\emph{Step 3. The term with $H(k',\zeta)^{-1}$ and $\Lt(k',\zeta)\le T_0$.}
By \eqref{kernel-est} the contribution of this region is bounded by
\begin{equation}\label{reaction-int}
 \begin{aligned}
 C\nu^{-\beta}
 &\sum_{\ell\ne0}\sum_{k'\in\Z}\iint_{\R^2}
 \big(T_0^{-1}+v(\ell,\eta)\big)F(\ell,\eta)F(k',\zeta)\\
 &\hspace{15mm}\times
 \frac{\la k'\ra^{1/6}F(\ell+k',\eta+\zeta)}
 {\sqrt{\ell^2+\eta^2}\,\la k',\zeta+tk'\ra^{2/3}}\dd\eta\dd\zeta .
 \end{aligned}
\end{equation}
We have extended the nonnegative integrand to all $(k',\zeta)$
after applying \eqref{kernel-est}. Apply Cauchy--Schwarz in
$(\ell,\eta,k',\zeta)$. Since
$T_0^{-2}=\nu^{2/5}\le\nu^{1/3}|\ell|^{2/3}$ for $\ell\ne0$,
the first factor satisfies
\[
 \left(\sum_{\ell\ne0}\int_\R\big(T_0^{-1}+v(\ell,\eta)\big)^2
 F(\ell,\eta)^2\dd\eta\right)^{1/2}\|F\|_2\lesssim\D^{1/2}E .
\]
In the other factor we change variables from $(k',\zeta)$ to
$(k,\xi)=(\ell+k',\eta+\zeta)$. Its square is estimated by
\eqref{echo-est} as follows:
\begin{align*}
 &\sum_{k\in\Z}\int_\R F(k,\xi)^2
 \sum_{\ell\ne0}\int_\R
 \frac{\la k-\ell\ra^{1/3}}
 {(\ell^2+\eta^2)\la k-\ell,\xi-\eta+t(k-\ell)\ra^{4/3}}
                  \dd\eta\dd\xi\\
 &\hspace{20mm}\lesssim\sum_{k\in\Z}\int_\R
 \Upsilon(t,k,\xi)F(k,\xi)^2\dd\xi\le\D .
\end{align*}
Thus \eqref{reaction-int} is bounded by $C\nu^{-\beta}E\D$.
This argument uses neither decay of the differentiated zero mode
nor enhanced dissipation at the output $k=0$. In the latter case
the positive term is supplied by $-\partial_t M_3(t,0,\xi)$.
Combining the three estimates gives \eqref{nllong}.
\end{proof}

\section{Instability by transport of high horizontal frequencies}\label{sec:instability}

We work in the original variables and use the Fourier normalization
of Section~\ref{sec:energy}. Fix an even, nonnegative, nonzero function
$G\in C_c^\infty((-1/10,1/10))$. For an integer $N\ge 3$ let
\begin{equation}\label{tr-data}
 \omega_{\rm in}(x,y)=\frac{M}{N^2}G(Ny)(\cos x+\cos Nx),
 \qquad 1\le M\le N^{1/4},\qquad \nu N^5\le1.
\end{equation}
Here and below $M$ is a scalar parameter, independent of the multipliers
of Sections~\ref{sec:energy}--\ref{sec:long}. Constants may depend on
$G$ and $s$, but not on $M,N,\nu$. We have $P_0\omega_{\rm in}=0$
and $\|u_{\rm in}\|_2\le\|\omega_{\rm in}\|_2$. By scaling in $y$
and orthogonality in $x$,
\begin{equation}\label{tr-size}
 \|\omega_{\rm in}\|_{H^s}\approx M N^{s-5/2}.
\end{equation}
Indeed, the mode $N$ alone gives the lower bound. We shall show that
at time $N$ the norm in \eqref{tr-size} has grown by a factor of at
least $c M^s$ if $M^2/\sqrt N$ is sufficiently small.

\subsection{Linear evolution of the first mode and the velocity error}
We solve the linearized Euler equation with only the $k=\pm1$
part of \eqref{tr-data} as initial data:
\[
 (\partial_t+y\partial_x)\omega_L=0,\qquad
 \omega_L(0,x,y)=\frac{M}{N^2}G(Ny)\cos x .
\]
Thus
\[
 \omega_L(t,x,y)=\frac{M}{N^2}G(Ny)\cos(x-ty),\qquad
 u_L=(-\partial_y,\partial_x)(-\Delta)^{-1}\omega_L .
\]
The initial vorticity omitted from $\omega_L$ has the same $L^2$ norm
as $\omega_L(0)$. Its contribution to the velocity, however, gains
a factor $N^{-1}$ in $L^2_tL^2$ under the linearized Navier--Stokes
evolution. We use this gain to estimate $u_{\nq}-u_L$.

\begin{lemma}\label{lem:tr-u}
For $N$ sufficiently large, the solution with data \eqref{tr-data}
satisfies
\begin{equation}\label{tr-u}
 \sup_{0\le t\le N}\big(\|u_0^1(t)\|_\infty+\|u_L(t)\|_\infty\big)
 \lesssim \frac M{N^3},\qquad
 \|u_{\nq}-u_L\|_{L^2(0,N;L^2)}\lesssim\frac{M^2}{N^{7/2}} .
\end{equation}
\end{lemma}

\begin{proof}
By incompressibility and the maximum principle,
\begin{equation}\label{tr-Lp}
 \|\omega(t)\|_p\le\|\omega_{\rm in}\|_p
 \lesssim M N^{-2-1/p},\qquad p=1,2,\infty .
\end{equation}
Since $u_0^2=0$, $\partial_y u_0^1=\omega_0$ and $u_0^1\in L^2$,
we have $\|u_0^1\|_\infty\le\|\omega_0\|_1\lesssim M N^{-3}$.
The Green function of $1-\partial_y^2$ is $e^{-|y|}/2$. It and its
first derivative are bounded, giving the same estimate for $u_L$.

For the second bound, the difference satisfies
\begin{align*}
 (\partial_t+y\partial_x-\nu\Delta)(\omega-\omega_L)
  &=-\partial_x(u^1\omega-\nu\partial_x\omega_L)
    -\partial_y(u^2\omega-\nu\partial_y\omega_L),\\
 (\omega-\omega_L)(0,x,y)&=\frac M{N^2}G(Ny)\cos Nx .
\end{align*}
On the characteristic $(k,\xi-kt)$, the linear propagator from
$\tau$ to $t$ has modulus at most one. At the output, the multiplier
from vorticity to velocity has modulus $(k^2+(\xi-kt)^2)^{-1/2}$
for $k\ne0$. For a derivative at time $\tau$ we use
\begin{equation}\label{tr-orr}
 \int_\tau^N\frac{k^2+(\xi-k\tau)^2}{k^2+(\xi-kt)^2}\dd t
 \le 2N+2N^2\int_\tau^N\frac{k^2}{k^2+(\xi-kt)^2}\dd t
 \lesssim N^2 .
\end{equation}
The initial difference is supported at $k=\pm N$, where the
integral of $(k^2+(\xi-kt)^2)^{-1}$ in time is at most $\pi/N^2$.
Duhamel's formula, Minkowski's inequality in $\tau$ and Plancherel's
identity therefore give
\begin{align}
 \|u_{\nq}-u_L\|_{L^2(0,N;L^2)}
 &\lesssim N^{-1}\|\omega_{\rm in}-\omega_L(0)\|_2 \notag\\
 &\quad+N\int_0^N
 \big(\|u\omega\|_2+\nu\|\nabla\omega_L\|_2\big)\dd t .
 \label{tr-duhamel}
\end{align}
The first term is $O(M N^{-7/2})$. Since
$\|\nabla\omega_L\|_2\lesssim M N^{-3/2}$ on $[0,N]$, the viscous
term is $O(\nu M N^{1/2})=O(M N^{-9/2})$. By the first estimate
in \eqref{tr-u} and \eqref{tr-Lp},
\[
 \|u\omega\|_2
 \le(\|u_0^1\|_\infty+\|u_L\|_\infty)\|\omega\|_2
     +\|u_{\nq}-u_L\|_2\|\omega\|_\infty
 \lesssim \frac{M^2}{N^{11/2}}+\frac M{N^2}\|u_{\nq}-u_L\|_2 .
\]
The last term contributes at most
$C M N^{-1/2}\|u_{\nq}-u_L\|_{L^2(0,N;L^2)}$ to
\eqref{tr-duhamel}. Since $M\le N^{1/4}$, it can be absorbed for
$N$ large. This proves \eqref{tr-u}.
\end{proof}

\subsection{The phase produced by the first mode}
By the formula for the Green function,
\[
 u_L^2(t,x,y)=-\frac M{2N^2}\int_\R e^{-|y-y'|}G(Ny')
                       \sin(x-ty')\dd y'.
\]
For $|Ny|\le1$ we replace the exponential by one and use the evenness
of $G$ to obtain
\begin{equation}\label{tr-leading}
 \left|u_L^2(t,x,y)+\frac M{2N^3}g(t/N)\sin x\right|
 \lesssim \frac M{N^4},\qquad
 g(\tau)=\int_\R G(y)\cos(\tau y)\dd y .
\end{equation}
We retain the effect of this velocity on the phase of the mode $N$.
Set
\begin{align}
 \psi(t,x,y)&=-\frac1{2N^2}\int_0^t \tau g(\tau/N)
                \sin\big(x-(t-\tau)y\big)\dd\tau,\label{tr-phase}\\
 \omega_{\rm app}(t,x,y)&=\omega_L(t,x,y)+\frac M{N^2}G(Ny)e^{-\nu N^2t^3/3}
              \cos\big(N(x-ty)+M\psi(t,x,y)\big).\label{tr-app}
\end{align}
Indeed, the term $-Nt u^2$ from the vertical derivative of $N(x-ty)$
is cancelled to leading order by
\[
 M(\partial_t+y\partial_x)\psi=-Nt\,\frac M{2N^3}g(t/N)\sin x .
\]
Keeping the phase inside the cosine is essential since $M$ need not
be bounded as $N\to\infty$.

\begin{lemma}\label{lem:tr-w}
Under the assumptions of Lemma~\ref{lem:tr-u},
\begin{equation}\label{tr-w}
 \sup_{0\le t\le N}\|\omega(t)-\omega_{\rm app}(t)\|_2
 \lesssim \frac{M^3}{N^3}
 \approx \frac{M^2}{\sqrt N}\|\omega_{\rm in}\|_2 .
\end{equation}
\end{lemma}

\begin{proof}
We compare the two vorticities using the velocity $u$ of the exact
solution in both transport terms. By \eqref{tr-u} and
\eqref{tr-leading}, on the strip $0\le t\le N$, $|Ny|\le1$ we have
\begin{equation}\label{tr-strip}
 \|u\|_{L^2_{t,x,y}}\lesssim\frac M{N^3},\qquad
 \left\|u^2+\frac M{2N^3}g(t/N)\sin x\right\|_{L^2_{t,x,y}}
 \lesssim\frac{M^2}{N^{7/2}} .
\end{equation}
Here the measure in $(t,y)$ is bounded and $M\le\sqrt N$.

Write $\theta=N(x-ty)+M\psi$ in this proof. For $i+j\le2$,
$|\partial_x^i\partial_y^j\psi|\lesssim N^j$, by \eqref{tr-phase}.
In particular
\[
 (\partial_t+y\partial_x+u\cdot\nabla)\theta
 =-Nt\left(u^2+\frac M{2N^3}g(t/N)\sin x\right)
       +Nu^1+M u^1\partial_x\psi+M u^2\partial_y\psi .
\]
When applied to the cosine in \eqref{tr-app}, the first term on the
right, including the prefactor, contributes at most
\[
 C M\sqrt N\left\|u^2+\frac M{2N^3}g(t/N)\sin x\right\|_{L^2_{t,x,y}}
 \lesssim \frac{M^3}{N^3}
\]
in $L^1(0,N;L^2)$, since $Nt\le N^2$. The other three terms,
the transport of $G(Ny)$ and $u\cdot\nabla\omega_L$ together are
bounded in the same norm by
\[
 C\frac{M^2}{N}\sqrt N\,\|u\|_{L^2_{t,x,y}}
 \lesssim \frac{M^3}{N^{7/2}} .
\]

It remains to combine diffusion with the derivative of the exponential
in \eqref{tr-app}. We have
\[
 \big||\nabla\theta|^2-N^2t^2\big|\lesssim M N^3,\qquad
 |\Delta\theta|\lesssim M N^2,\qquad |\partial_y\theta|\lesssim N^2 .
\]
Differentiating the product in \eqref{tr-app} twice thus gives, pointwise,
\[
 \big|\Delta\omega_{\rm app}
       +N^2t^2(\omega_{\rm app}-\omega_L)\big|
 \lesssim M^2 N\,\ind_{|Ny|\le1}.
\]
After multiplication by $\nu$ its $L^1(0,N;L^2)$ norm is at most
$C\nu M^2 N^{3/2}\le C M^2 N^{-7/2}$. We conclude that
\[
 \int_0^N\|(\partial_t+y\partial_x+u\cdot\nabla-\nu\Delta)
                     \omega_{\rm app}\|_2\dd t\lesssim M^3 N^{-3}.
\]
The two vorticities agree at $t=0$. The $L^2$ energy inequality for
their difference now gives \eqref{tr-w}, since the transport field
is divergence free.
\end{proof}

\subsection{Growth of the Sobolev norm}
We show that the phase in \eqref{tr-app} creates vertical oscillations
that persist under a horizontal translation at each height.

\begin{lemma}\label{lem:tr-growth}
For $0<s\le5/6$, if $N$ is sufficiently large and $M^2/\sqrt N$ is
sufficiently small, then
\begin{equation}\label{tr-growth}
 \inf_\Phi\|\omega_{\nq}(N,x+Ny+\Phi(y),y)\|_{H^s}
       \gtrsim M^s\|\omega_{\rm in}\|_{H^s}.
\end{equation}
\end{lemma}

\begin{proof}
By \eqref{tr-phase}, at time $N$ we have
\begin{equation}\label{tr-a}
 \psi(N,x+Ny,y)=\operatorname{Im}\big(e^{ix}a(Ny)\big),\qquad
 a(y)=-\frac12\int_0^1\tau g(\tau)e^{i\tau y}\dd\tau .
\end{equation}
Since $g>0$ on $[0,1]$, the real part of $a$ is strictly negative
on $|y|\le1/10$. Moreover,
\[
 \frac{\dd}{\dd y}|a(y)|^2
 =-\frac14\int_0^1\int_0^1
 \tau t\,g(\tau)g(t)(\tau-t)\sin\big((\tau-t)y\big)\dd t\dd\tau<0
 \qquad(0<y<1/10).
\]
Choose a closed interval $I\subset(0,1/10)$ of positive length on
which $G$ and $-\partial_y|a|$ are bounded below by a positive
constant. Fix $h_0>0$ smaller than half the length of $I$ and put
$h=h_0/(MN)$. For $Ny$ in the left half of $I$, both $Ny$ and
$N(y+h)$ belong to $I$. For every $\Phi$ we then have
\begin{equation}\label{tr-modulus}
 M\big|e^{i\Phi(y+h)}a(N(y+h))-e^{i\Phi(y)}a(Ny)\big|
 \ge M\big||a(N(y+h))|-|a(Ny)|\big|\gtrsim h_0 .
\end{equation}

Consider the positive exponential in the cosine in \eqref{tr-app},
omitting its constant prefactor:
\[
 f(x,y)=G(Ny)\exp\!\left\{iNx+iM\operatorname{Im}
                              \big(e^{ix}a(Ny)\big)\right\}.
\]
For $Ny$ in the left half of $I$, the absolute value of the normalized
$x$-inner product of $f(x+\Phi(y+h),y+h)$ and $f(x+\Phi(y),y)$ equals
\[
 G(N(y+h))G(Ny)
 \left|\frac1{2\pi}\int_\T e^{ir\sin x}\dd x\right|,
\]
where $r$ is the left hand side of \eqref{tr-modulus}. Indeed the
factor $e^{iN(\Phi(y+h)-\Phi(y))}$ has modulus one, and a translation
of $x$ gives the displayed integral. The absolute value of the average
is strictly less than one for $r>0$, since the integrand is not
constant. It tends to zero as $r\to\infty$ by the Riemann--Lebesgue
lemma, since the average equals
$\pi^{-1}\int_{-1}^1 e^{irt}(1-t^2)^{-1/2}\dd t$.
By continuity and \eqref{tr-modulus} it is bounded away from one
uniformly in $y,M,N,\Phi$. We obtain after integration in $y$
\begin{equation}\label{tr-diff}
 \|f(x+\Phi(y+h),y+h)-f(x+\Phi(y),y)\|_2\gtrsim N^{-1/2}.
\end{equation}

To pass to the real solution, project in $x$ onto $k\ge N/2$.
This projection commutes with every translation $x\mapsto x+\Phi(y)$
and eliminates the first mode. Since
\[
 \|\partial_x(e^{-iNx}f)\|_2\lesssim M N^{-1/2},
\]
the part of $f$ with $k<N/2$ and the part of $\overline f$ with
$k\ge N/2$ each have $L^2$ norm at most $C M N^{-3/2}$.
Consequently, by \eqref{tr-app} and \eqref{tr-w}, the projection of
$\omega_{\nq}(N,x+Ny+\Phi(y),y)$ differs from
$\frac{M}{2N^2}e^{-\nu N^5/3} f(x+\Phi(y),y)$ in $L^2$ by at most
\[
 C M N^{-5/2}\left(\frac M N+\frac{M^2}{\sqrt N}\right).
\]
The difference in $y$ of step $h$ has $L^2$ operator norm at most two.
Since $e^{-\nu N^5/3}\ge e^{-1/3}$, \eqref{tr-diff} gives a lower
bound $c M N^{-5/2}$ for this difference of the projected solution.
On the other hand, by $|e^{ih\xi}-1|\le 2|h\xi|^s$, the same norm is
bounded above by
\[
 2h^s\|\omega_{\nq}(N,x+Ny+\Phi(y),y)\|_{H^s}.
\]
If the translated function is not in $H^s$, its norm is understood
to be infinite. Substituting $h=h_0/(MN)$ and using \eqref{tr-size}
proves \eqref{tr-growth}.
\end{proof}

\begin{proof}[Proof of Theorem~\ref{thm:instability}]
First let $0<s<5/6$. In \eqref{tr-data} take
\[
 M=N^{(5/6-s)/4},\qquad
 N^{5/2-s}M^{-1-s/2}\approx\nu^{-1/3}.
\]
The power of $N$ on the left is
$5/3+(5/6-s)(1-(1+s/2)/4)>5/3$. Taking the integer part of the
positive real solution of the corresponding equality gives $\nu N^5\to0$ and
$M^2/\sqrt N\to0$. By \eqref{tr-size} and \eqref{tr-growth},
\[
 \|\omega_{\rm in}\|_{H^s}\approx \nu^{1/3}M^{-s/2},\qquad
 \inf_\Phi\|\omega_{\nq}(N,x+Ny+\Phi(y),y)\|_{H^s}
          \gtrsim \nu^{1/3}M^{s/2}.
\]
Since $M$ is comparable to a positive power of $\nu^{-1}$, choosing
$\delta>0$ sufficiently small gives \eqref{instability} with $T=N$.

Finally let $0<s\le5/6$ and choose
\[
 N=\lfloor\nu^{-1/5}\rfloor,\qquad
 M=\min\left\{N^{1/8},
       \left(\frac{\rho_\nu}{\nu^{\beta(s)}}\right)^{1/2}\right\}.
\]
Then $\nu N^5\le1$, $M\to\infty$ and $M^2/\sqrt N\to0$. Since
$\|\omega_{\rm in}\|_{H^s}\approx M\nu^{\beta(s)}=o(\rho_\nu)$,
\eqref{tr-growth} proves \eqref{sharp-radius}.
\end{proof}

\section*{Disclosure of AI assistance}
Without AI assistance, the author identified the critical Sobolev exponent
$s=5/6$ and chose to split the stability analysis at time $T_0=\nu^{-1/5}$.
The author proposed to AI using interactions between
nonzero Fourier modes, rather than interactions with the zero mode,
to construct the instability that establishes the sharpness of $s=5/6$, when AI thought $s=1/2$ (not $5/6$) should be the goal.

The author used ChatGPT (OpenAI) to help work out the details of the instability construction, derive and check estimates, 
and revise the manuscript. The author takes full responsibility
for the contents of the paper, including the mathematical results and their proofs.

\end{document}